\documentclass[11pt]{amsart}
\usepackage[margin=1in]{geometry}
\usepackage[T1]{fontenc}
\usepackage{iftex}
\ifPDFTeX\usepackage[utf8]{inputenc}\fi
\usepackage[english]{babel}
\usepackage{lmodern,amsmath,amssymb,amsthm,graphicx}
\usepackage{enumitem,microtype,xcolor,needspace}
\microtypesetup{expansion=false}
\definecolor{linkblue}{rgb}{0,0,0.8}
\definecolor{citegreen}{rgb}{0,0.5,0}
\usepackage[colorlinks,hypertexnames=false,linkcolor=linkblue,citecolor=citegreen,urlcolor=linkblue]{hyperref}
\hypersetup{pdftitle={Connectivity and planarity in uniquely hamiltonian graphs},pdfauthor={On-Hei Solomon Lo}}
\graphicspath{{figures/}}
\allowdisplaybreaks
\newtheorem{theorem}{Theorem}[section]
\newtheorem{lemma}[theorem]{Lemma}
\newtheorem{proposition}[theorem]{Proposition}
\newtheorem{claim}[theorem]{Claim}
\newtheorem{corollary}[theorem]{Corollary}
\theoremstyle{definition}
\newtheorem{definition}[theorem]{Definition}
\theoremstyle{plain}
\newtheorem{conjecture}[theorem]{Conjecture}
\newtheorem{question}[theorem]{Question}
\theoremstyle{remark}
\newtheorem{remark}[theorem]{Remark}
\newcommand{\bd}{\partial}
\newcommand{\B}{\mathrm{B}}
\newcommand{\BB}{\mathrm{B}^{+}}
\newcommand{\cF}{\mathcal{F}}
\title[Uniquely hamiltonian graphs]{Connectivity and planarity in uniquely hamiltonian graphs}
\author{On-Hei Solomon Lo}
\thanks{School of Mathematical Sciences, Key Laboratory of Intelligent Computing and Applications (Tongji University), Ministry of Education, Tongji University, Shanghai 200092, China. This research was supported by the Fundamental Research Funds for the Central Universities.}
\date{}
\begin{document}
	\begin{abstract}
		Fleischner conjectured that every uniquely hamiltonian graph has vertex connectivity at most three, and Thomassen asked whether the minimum degree of uniquely hamiltonian graphs is bounded by an absolute constant. For every integer $k\ge2$, we construct triangle-free uniquely hamiltonian graphs with vertex connectivity and minimum degree both equal to $k$. This disproves Fleischner's conjecture and answers Thomassen's question in the negative. In contrast, planar uniquely hamiltonian graphs must contain vertices of small degree. Bondy and Jackson conjectured that every such graph has at least two vertices of degree two. We prove this conjecture.
	\end{abstract}
	\maketitle
	
	\section{Introduction}\label{sec:intro}
	
	A graph is \emph{uniquely hamiltonian} if it contains exactly one Hamilton cycle. All graphs considered here are finite and simple unless otherwise specified. A classical theorem of C.\ A.\ B.\ Smith (see~\cite{Tutte1946}) asserts that each edge of a cubic graph belongs to an even number of Hamilton cycles. Thomason~\cite{Thomason1978} extended Smith's theorem by showing that if every vertex of a graph has odd degree, then each edge belongs to an even number of Hamilton cycles.
	
	By Thomason's theorem, a uniquely hamiltonian regular graph must have even degree. Sheehan proposed the following conjecture.
	\begin{conjecture}[Sheehan~\cite{Sheehan1975}]
		There is no uniquely hamiltonian $4$-regular graph.
	\end{conjecture}
	By Petersen's $2$-factor theorem~\cite{Petersen1891}, every regular graph of positive even degree admits a $2$-factorization. Thus, if $C$ is a Hamilton cycle of an $r$-regular graph $G$ with $r\ge4$ even, then $G-E(C)$ has a $2$-factor whose union with $C$ is a $4$-regular spanning subgraph of $G$. Together with Thomason's theorem, this shows that Sheehan's conjecture would rule out uniquely hamiltonian $r$-regular graphs for every $r\ge3$. In this direction, Thomassen~\cite{Thomassen1998} proved that every $r$-regular hamiltonian graph with $r\ge300$ contains a second Hamilton cycle. The threshold $300$ was subsequently lowered to $23$ by Haxell, Seamone and Verstra\"ete~\cite{HaxellSeamoneVerstraete2007}, and more recently to $17$ in a preprint by Liu, Liu and Ning~\cite{LiuLiuNing2026}.
	
	Without regularity, Entringer and Swart~\cite{EntringerSwart1980} constructed uniquely hamiltonian graphs of minimum degree three. Bondy~\cite{Bondy1995} asked whether minimum degree four is possible.
	Fleischner~\cite{Fleischner2014} answered this affirmatively, constructing infinite families with degrees four and fourteen, including $3$-connected examples. Brinkmann and De Pauw~\cite{BrinkmannDePauw2024} subsequently realized every finite degree set with minimum four, apart from the possible exceptions $\{4\}$, $\{4,5\}$ and $\{4,6\}$; their examples can be made $3$-connected.
	
	Connectivity and minimum degree have also been studied for graphs with a bounded number of Hamilton cycles. Thomassen and Zamfirescu~\cite{ThomassenZamfirescu2021} constructed an infinite family of $4$-regular $4$-connected graphs with a constant number of Hamilton cycles. Zamfirescu~\cite{Zamfirescu2022} obtained $3$-connected graphs of arbitrary prescribed minimum degree with a bounded number of Hamilton cycles.
	
	Fleischner's splicing operation, used to construct $3$-connected uniquely hamiltonian graphs of minimum degree four, introduces triangles as well as vertex cuts of size at most three. The presence of triangles prompted him to ask whether there exists a triangle-free uniquely hamiltonian graph of minimum degree at least three.
	Seamone~\cite{Seamone2015} answered this question affirmatively by constructing triangle-free uniquely hamiltonian graphs in which exactly two vertices have degree four and all other vertices have degree three. Royle's graph on $18$ vertices, described by Goedgebeur, Meersman and Zamfirescu~\cite{GoedgebeurMeersmanZamfirescu2020}, is another such example.
	\Needspace{4\baselineskip}
	The restriction on connectivity led Fleischner to propose the following conjecture.
	\begin{conjecture}[Fleischner~\cite{Fleischner2014}]\label{conj:fleischner}
		Every uniquely hamiltonian graph has vertex connectivity at most three.
	\end{conjecture}
	Fleischner's conjecture also appears in~\cite{BondyMurty2008,Bondy2014}.
	
	Having established that every regular hamiltonian graph of sufficiently large degree contains a second Hamilton cycle, Thomassen considered whether the regularity assumption could be replaced by a sufficiently large minimum-degree condition. The following question arises naturally from this discussion.
	\begin{question}[Thomassen~\cite{Thomassen1998}]\label{question:degree}
		Is the minimum degree of uniquely hamiltonian graphs bounded by an absolute constant?
	\end{question}
	
	We disprove Conjecture~\ref{conj:fleischner} and answer Question~\ref{question:degree} in the negative. Moreover, we show that vertex connectivity and minimum degree can be made arbitrarily large simultaneously, even among triangle-free uniquely hamiltonian graphs. Write $\kappa(G)$ and $\delta(G)$ for the vertex connectivity and minimum degree of $G$, respectively. We prove the following in Section~\ref{sec:highly-connected}.
	
	\begin{theorem}\label{thm:allk-trianglefree}
		For every integer $k\ge2$, there is an integer $N_k$ such that, for every integer $n\ge N_k$, there exists a triangle-free uniquely hamiltonian graph $G$ of order $n$ satisfying $\kappa(G)=\delta(G)=k$.
	\end{theorem}
	
	The main idea of our construction is to control the possible Hamilton paths in the components obtained by deleting a suitable set of vertices. By restricting the possible end-vertices of these paths, we force a unique Hamilton cycle while allowing additional edges to be introduced to increase connectivity. The construction proceeds recursively, with the attachments at each stage chosen so that the resulting graphs are triangle-free.
	
	Bondy and Jackson~\cite{BondyJackson1998} showed that the minimum degree of a uniquely hamiltonian graph of order $n$ is $O(\log n)$. Abbasi and Jamshed~\cite{AbbasiJamshed2006} subsequently improved their bound, proving that every uniquely hamiltonian graph $G$ of order $n$ satisfies
	\[
	\delta(G)\le\frac{\log n}{\log(3/2)}+2.
	\]
	Here and throughout, all unqualified logarithms are natural. The order bounds derived in Section~\ref{sec:orders} show that, for every sufficiently large integer $n$, there exists a triangle-free uniquely hamiltonian graph $G$ of order $n$ satisfying
	\begin{equation}\label{eq:lower-bound}
		\kappa(G)=\delta(G)\ge\left(\frac14-o(1)\right)\frac{\log n}{\log\log n}.
	\end{equation}
	The lower and upper bounds differ by a factor of order $\log\log n$.
	
	For planar graphs, Conjecture~\ref{conj:fleischner} follows from Tutte's theorem~\cite{Tutte1956}, which implies that every edge of a $4$-connected planar graph belongs to a Hamilton cycle. Thomassen~\cite{Thomassen1983} subsequently proved that every $4$-connected planar graph is hamiltonian-connected.
	
	Bondy and Jackson~\cite{BondyJackson1998} proved that every planar uniquely hamiltonian graph has at least two vertices of degree at most three. They also proved that every bipartite uniquely hamiltonian graph has at least two vertices of degree two in each part of the bipartition and showed that this bound is sharp. They proposed the following strengthening of their result for planar graphs.
	
	\begin{conjecture}[Bondy and Jackson~\cite{BondyJackson1998}]\label{conj:bondy-jackson}
		Every planar uniquely hamiltonian graph has at least two vertices of degree two.
	\end{conjecture}
	
	Goedgebeur, Meersman and Zamfirescu~\cite{GoedgebeurMeersmanZamfirescu2020} obtained several equivalent formulations of Conjecture~\ref{conj:bondy-jackson} and verified it for graphs of order at most $16$. Klocker, Fleischner and Raidl~\cite{KlockerFleischnerRaidl2020} studied cycles through a prescribed edge and showed, in particular, that a planar uniquely hamiltonian graph of minimum degree at least three must have more than $25$ vertices.
	
	We prove Conjecture~\ref{conj:bondy-jackson} in Section~\ref{sec:planar}. More precisely, we establish the following theorem, which strengthens Theorem~5(a) of Bondy and Jackson~\cite{BondyJackson1998} by replacing the degree bound three with two.
	
	\begin{theorem}\label{thm:planar-edge}
		Let $G$ be a planar graph and let $st\in E(G)$. If exactly one Hamilton cycle of $G$ contains $st$, then there is a vertex $v\in V(G)\setminus\{s,t\}$ with $d_G(v)=2$.
	\end{theorem}
	
	\begin{corollary}\label{cor:bondy-jackson}
		Every planar uniquely hamiltonian graph has at least two vertices of degree two.
	\end{corollary}
	
	\begin{proof}
		Let $C$ be the unique Hamilton cycle of $G$, and choose an edge $st$ of $C$ with $s$ of minimum degree in $G$. By Theorem~\ref{thm:planar-edge}, some vertex $v\notin\{s,t\}$ has degree two. Since $2\le d_G(s)\le d_G(v)$, both $s$ and $v$ have degree two.
	\end{proof}
	
	The bound is sharp as deleting an edge from $K_4$ gives a uniquely hamiltonian planar graph with exactly two vertices of degree two. In Section~\ref{subsec:planar-formulation}, we show that Theorem~\ref{thm:planar-edge} is equivalent to Conjecture~\ref{conj:bondy-jackson}.
	
	\section{Highly connected uniquely hamiltonian graphs}\label{sec:highly-connected}
	
	We prove Theorem~\ref{thm:allk-trianglefree} by constructing rooted graphs with prescribed Hamilton paths and boundary properties. We first establish the necessary tools, then raise the boundary level recursively and assemble the rooted graphs into uniquely hamiltonian graphs of the required connectivity.
	
	\subsection{Rooted graphs}\label{sec:prelim}
	
	For a set $D\subseteq V(H)$, we denote by $\bd_H D$ the set of vertices of $H$ outside $D$ having a neighbor in $D$. We use the characteristic function
	\[
	\chi_D(v)=\begin{cases}
		1,&v\in D,\\
		0,&v\notin D.
	\end{cases}
	\]
	A Hamilton $uv$-path of a graph is a spanning path of that graph with distinct end-vertices $u$ and $v$.
	
	\begin{definition}\label{def:rooted}
		A \emph{rooted graph} consists of a graph $H$, distinct vertices $w,x$, and a set $U\subseteq V(H)$ with $w\in U$ and $x\notin U$. We call $w$ the root, $x$ the terminal, and the vertices of $U$ protected. Its \emph{path conditions} are $(\mathrm{P1})$ there is exactly one Hamilton $wx$-path, and $(\mathrm{P2})$ there is no Hamilton $wu$-path for any $u\in U$. For an integer $j\ge2$, its \emph{boundary condition} is
		\begin{equation}\label{eq:B}
			|\bd_H D|\ge j
			\qquad\text{for }\varnothing\ne D\subseteq V(H)\setminus(U\cup\{x\}).
			\tag{$\B_j$}
		\end{equation}
		The rooted graph is \emph{admissible at level $j$} if it satisfies the path conditions and \eqref{eq:B}, has $d_H(x)=2$, is triangle-free, and both $H[U]$ and $H-U$ are bipartite.
	\end{definition}
	
	We will attach the protected vertices to vertices of a separator. The path conditions ensure that a Hamilton path starting at the root cannot end at a protected vertex, whereas the terminal is an end-vertex of exactly one such path. The boundary condition concerns the sets that contain neither protected vertices nor the terminal; it will enable us to prove high connectivity in the final graph. The bipartitions of $H[U]$ and $H-U$ are chosen independently of each other. They will allow us to add edges without creating triangles.
	
	As an initial admissible rooted graph of level two, take the cycle $wabxw$ and put $U=\{w\}$. Its unique Hamilton $wx$-path is $wabx$, and the boundary condition $(\B_2)$ clearly holds.
	
	For a vertex set $C\subseteq V(H)\setminus U$, we consider the following additional boundary condition:
	\begin{equation}\label{eq:color-boundary}
		|\bd_H D|\ge j+1\qquad\text{if }D\subseteq V(H)\setminus(U\cup\{x\})
		\text{ and }D\cap C\ne\varnothing.
		\tag{$\B_{j,C}$}
	\end{equation}
	
	In our construction, we will also encounter rooted graphs whose terminals have degree greater than two. The following lemma extends the boundary condition to sets containing the terminal when its degree is sufficiently large.
	
	\begin{lemma}\label{lem:strengthen}
		Suppose a rooted graph satisfies $(\B_j)$ and $d_H(x)\ge j-1$. Then
		\begin{equation}\label{eq:Bplus}
			|\bd_H D|\ge j-\chi_D(x)
			\qquad\text{for }\varnothing\ne D\subseteq V(H)\setminus U.
			\tag{$\BB_j$}
		\end{equation}
		If it also satisfies $(\B_{j,C})$ for a set $C$ not containing $x$, then $|\bd_H D|\ge j+1-\chi_D(x)$ for every $D\subseteq V(H)\setminus U$ with $D\cap C\ne\varnothing$.
	\end{lemma}
	\begin{proof}
		Let $\varnothing\ne D\subseteq V(H)\setminus U$.
		
		If $x\notin D$, then $(\B_j)$ directly implies $|\bd_H D|\ge j$. If $D=\{x\}$, then $|\bd_H D|=d_H(x)\ge j-1$. Otherwise, $D\setminus\{x\}$ is nonempty and avoids $U\cup\{x\}$. Applying $(\B_j)$ to this set, we obtain $|\bd_H D|\ge |\bd_H(D\setminus\{x\})|-1\ge j-1$. This proves $(\BB_j)$.
		
		For the second assertion, suppose that $D\cap C\ne\varnothing$. Since $x\notin C$, the set $D\setminus\{x\}$ also meets $C$ and is therefore nonempty. Applying $(\B_{j,C})$ in place of $(\B_j)$ in the preceding argument yields $|\bd_H D|\ge j+1-\chi_D(x)$, as required.
	\end{proof}
	
	The terminal of an admissible rooted graph has degree two. To apply Lemma~\ref{lem:strengthen} to such graphs at levels $j\ge4$, we first need to increase the degree of the terminal. The following lemma shows how to do so while preserving the other required properties.
	
	\begin{lemma}\label{lem:amplify}
		Let $(H,w,x,U)$ be an admissible rooted graph of level $j$ and order $h$. Fix a bipartition of $H-U$ with classes $C_0,C_1$, where $x\in C_0$. For every integer $t\ge1$, there is a rooted graph $(F_t,w_t,x_t,U_t)$ obtained from the disjoint union of $t-1$ copies of $H-x$ and one copy of $H$ by adding edges. For each $i\in\{0,1\}$, let $C_i^{(t)}$ be the set of vertices in these copies corresponding to vertices of $C_i$. The following properties hold.
		
		The rooted graph $(F_t,w_t,x_t,U_t)$ satisfies $(\mathrm{P1})$, $(\mathrm{P2})$ and $(\B_j)$. For each $i\in\{0,1\}$, if $H$ satisfies $(\B_{j,C_i})$, then $F_t$ satisfies $(\B_{j,C_i^{(t)}})$.
		
		The graph $F_t$ is triangle-free, has order $t(h-1)+1$ and satisfies $d_{F_t}(x_t)=t+1$. The sets $C_0^{(t)}$ and $C_1^{(t)}$ form a bipartition of $F_t-U_t$, with $x_t\in C_0^{(t)}$. The graph $F_t[U_t]$ is bipartite and contains an edge whenever $H[U]$ does.
	\end{lemma}
	
	\begin{proof}
		Let $a,b$ be the two neighbors of $x$, labeled so that the unique Hamilton $wx$-path ends with $ax$.
		
		Set $(F_1,w_1,x_1,U_1)=(H,w,x,U)$ and $C_i^{(1)}=C_i$ for $i\in\{0,1\}$. Since $H$ is admissible at level $j$, all the assertions hold for $t=1$.
		
		Suppose now that $t\ge1$ and that $(F_t,w_t,x_t,U_t)$ satisfies all the assertions. By taking a disjoint copy of $H$ if necessary, we may assume that $H$ and $F_t$ are vertex-disjoint. We construct $F_{t+1}$ from the disjoint union of $H-x$ and $F_t$ by adding the edges $aw_t$ and $bx_t$. We set $w_{t+1}=w$, $x_{t+1}=x_t$ and $U_{t+1}=U\cup U_t$; see Figure~\ref{fig:amplification}. For each $i\in\{0,1\}$, we set $C_i^{(t+1)}=(C_i\setminus\{x\})\cup C_i^{(t)}$.
		
		\begin{figure}[htbp]
			\centering
			\includegraphics[scale=1.2]{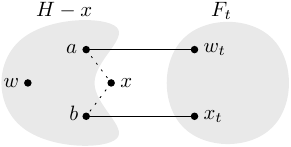}
			\caption{Construction of $F_{t+1}$ by deleting $x$ and adding $aw_t$ and $bx_t$. The vertices $w$ and $b$ may coincide.}
			\label{fig:amplification}
		\end{figure}
		
		Every Hamilton $w_{t+1}x_{t+1}$-path in $F_{t+1}$ uses exactly one of $aw_t$ and $bx_t$, since its end-vertices lie in different parts of the construction. It cannot use $bx_t$, as it would then reach its terminal $x_t$ before visiting the other vertices of $F_t$. Thus the Hamilton $w_{t+1}x_{t+1}$-paths in $F_{t+1}$ are precisely those obtained by concatenating a Hamilton $wa$-path in $H-x$ and a Hamilton $w_tx_t$-path in $F_t$ via $aw_t$. By $(\mathrm{P1})$ for $H$ and $F_t$ and the choice of $a$, both constituent paths exist and are unique. Hence $F_{t+1}$ satisfies $(\mathrm{P1})$.
		
		Suppose there is a Hamilton path $P$ in $F_{t+1}$ from $w_{t+1}$ to a vertex $u\in U_{t+1}$. If $u\in U_t$, then $P$ uses exactly one of $aw_t$ and $bx_t$. In the former case, $u\ne w_t$, since $P$ must visit every vertex of $F_t$ after entering at $w_t$. Its restriction to $F_t$ is then a Hamilton $w_tu$-path, contradicting $(\mathrm{P2})$ for $F_t$. In the latter case, the part of $P$ in $H-x$, followed by $bx$, is a Hamilton $wx$-path in $H$ ending with $bx$, contradicting $(\mathrm{P1})$ for $H$. If instead $u\in U$, then $P$ uses both $aw_t$ and $bx_t$. Replacing the subpath of $P$ between $a$ and $b$ through $F_t$ by $axb$ yields a Hamilton $wu$-path in $H$, contradicting $(\mathrm{P2})$ for $H$. Hence $F_{t+1}$ satisfies $(\mathrm{P2})$.
		
		We next verify the boundary conditions. Let $\varnothing\ne D\subseteq V(F_{t+1})\setminus(U_{t+1}\cup\{x_{t+1}\})$, and put $D_H=D\cap V(H-x)$ and $D_F=D\cap V(F_t)$. Note that $\bd_H D_H\setminus\{x\}$ and $\bd_{F_t}D_F$ are disjoint subsets of $\bd_{F_{t+1}}D$.
		
		If $D_F\ne\varnothing$, then $(\B_j)$ for $F_t$ implies that $|\bd_{F_{t+1}}D|\ge|\bd_{F_t}D_F|\ge j$. Suppose instead that $D_F=\varnothing$. If $x\in\bd_H D_H$, then at least one of $a,b$ belongs to $D_H$, and hence at least one of $w_t,x_t$ belongs to $\bd_{F_{t+1}}D$. Thus, whether or not $x\in\bd_H D_H$, we have $|\bd_{F_{t+1}}D|\ge|\bd_H D_H|\ge j$, where the last inequality follows from $(\B_j)$ for $H$. Hence $F_{t+1}$ satisfies $(\B_j)$.
		
		Suppose further that $H$ satisfies $(\B_{j,C_i})$ for some $i\in\{0,1\}$ and that $D\cap C_i^{(t+1)}\ne\varnothing$. If $D_F\cap C_i^{(t)}\ne\varnothing$, then $(\B_{j,C_i^{(t)}})$ for $F_t$ implies that $|\bd_{F_{t+1}}D|\ge|\bd_{F_t}D_F|\ge j+1$. Otherwise, $D_H\cap C_i\ne\varnothing$, so $|\bd_H D_H|\ge j+1$ by $(\B_{j,C_i})$ for $H$. If $D_F=\varnothing$, the preceding argument shows that $|\bd_{F_{t+1}}D|\ge|\bd_H D_H|\ge j+1$. If $D_F\ne\varnothing$, then
		\[
		|\bd_{F_{t+1}}D|\ge|\bd_H D_H|-1+|\bd_{F_t}D_F|\ge 2j\ge j+1.
		\]
		Hence $F_{t+1}$ satisfies $(\B_{j,C_i^{(t+1)}})$.
		
		Since $H-x$ and $F_t$ are triangle-free and the two edges between them are independent, $F_{t+1}$ is triangle-free. By the construction and the induction hypothesis, $|V(F_{t+1})|=|V(F_t)|+h-1=(t+1)(h-1)+1$ and $d_{F_{t+1}}(x_{t+1})=d_{F_t}(x_t)+1=t+2$.
		
		We now verify the two bipartitions. Since $w_t\in U_t$, the only possible edge between $H-x$ and $F_t$ in $F_{t+1}-U_{t+1}$ is $bx_t$. If this edge is present, then $b\notin U$, and hence $b\in C_1$ since $bx\in E(H)$ and $x\in C_0$. By induction, $x_t\in C_0^{(t)}$. Thus $C_0^{(t+1)}$ and $C_1^{(t+1)}$ form a bipartition of $F_{t+1}-U_{t+1}$, with $x_{t+1}\in C_0^{(t+1)}$.
		
		By assumption and induction, both $H[U]$ and $F_t[U_t]$ are bipartite. Since $x_t\notin U_t$, the only possible edge between these two subgraphs in $F_{t+1}[U_{t+1}]$ is $aw_t$. Consequently, $F_{t+1}[U_{t+1}]$ is bipartite. Moreover, since $H[U]$ is an induced subgraph of $F_{t+1}[U_{t+1}]$, the latter contains an edge whenever $H[U]$ does.
		
		This completes the induction.
	\end{proof}
	
	We conclude these preliminary observations with a counting lemma concerning Hamilton cycles.
	
	Let $G$ be a graph, let $S\subseteq V(G)$, and let $K$ be a component of $G-S$. For distinct $u,v\in S$, we say that $K$ \emph{joins} $u$ and $v$ in $G$ if there is a $uv$-path in $G$ whose internal vertex set is precisely $V(K)$. Such a path is a \emph{$uv$-traversal} of $K$, or simply a traversal of $K$. If there is exactly one such path, we say that $K$ joins $u$ and $v$ uniquely in $G$.
	
	\begin{lemma}\label{lem:count}
		Let $S$ be a set of $h\ge2$ vertices of a graph $G$.
		\begin{enumerate}[label=\textup{(\roman*)},leftmargin=2.5em]
			\item If $G-S$ has $h$ components, every Hamilton cycle of $G$ traverses each component exactly once and uses no edge within $S$.
			\item If $G-S$ has $h-1$ components and $e_0$ is an edge within $S$, every Hamilton cycle containing $e_0$ traverses each component exactly once and uses no other edge within $S$.
		\end{enumerate}
	\end{lemma}
	\begin{proof}
		Suppose a Hamilton cycle $C$ uses $m$ edges within $S$ and $c$ edges between $S$ and $G-S$. Then $2h=\sum_{v\in S}d_C(v)=2m+c$. At least two edges of $C$ join each component of $G-S$ to $S$. Thus, in (i), $c\ge2h$, forcing $m=0$ and $c=2h$. In (ii), since $C$ contains $e_0$, we have $m\ge1$ and $c\ge2(h-1)$, forcing $m=1$ and $c=2(h-1)$. In either case, exactly two edges of $C$ join each component of $G-S$ to $S$, so $C$ traverses each component exactly once.
	\end{proof}
	
	\subsection{The inductive construction}\label{sec:induction}
	
	We next show how to construct an admissible rooted graph of level $j+1$ from an admissible rooted graph $(H,w,x,U)$ of level $j$. We start with a bipartition of $H-U$ with classes $C_0,C_1$, where $x\in C_0$. The construction uses two successive steps, each producing an admissible rooted graph of level $j$ and extending the existing class labels. In the first step, we establish $(\B_{j,C_0})$ and choose the new terminal to belong to $C_1$. In the second step, we establish $(\B_{j,C_1})$ while preserving $(\B_{j,C_0})$. Together, these two conditions imply $(\B_{j+1})$. Treating the two classes separately allows us to increase the boundary bound while preserving triangle-freeness. We first describe two ingredients for controlling the possible Hamilton paths in the construction.
	
	\subsubsection{The initial component}\label{subsec:rim}
	
	We first describe a connected graph $R$ that will form a component of $M-W$, where the graph $M$ and its vertex set $W$ will be specified in Section~\ref{subsec:partial-lift}. By choosing the attachments of $R$ to $W$, we will control the possible traversals of $R$ in $M$ and establish a boundary property needed in the inductive construction.
	
	Fix an integer $j\ge2$ and consider the cycle $v_0v_1\cdots v_{8j-1}v_0$, which we call the rim. For each $s\in\{0,1,2,3\}$, let $A_s=\{v_{4i+s}:0\le i<2j\}$, and let $y=v_{8j-1}$.
	
\begin{figure}[htbp]
		\centering
		\includegraphics[scale=1.2]{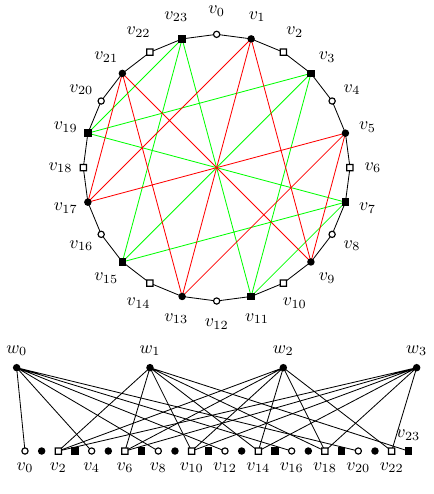}
		\caption{The initial component for $j=3$: the graph $R$ (top) and its attachments to $W$ (bottom). The red and green edges form copies of $K_{3,3}$ on $A_1$ and $A_3$, respectively. The edge $v_{22}w_1$ is omitted.}
		\label{fig:rim}
	\end{figure}

	We now add edges within each of the two sets $A_1$ and $A_3$. Let $I_0=\{0,\ldots,j-2\}\cup\{2j-1\}$ and $I_1=\{j-1,\ldots,2j-2\}$, which partition $\{0,\ldots,2j-1\}$ into two sets of size $j$. For each $s\in\{1,3\}$, add all edges $v_{4i+s}v_{4i'+s}$ with $i\in I_0$ and $i'\in I_1$. Denote the resulting graph by $R$. Thus, each of $R[A_1]$ and $R[A_3]$ is isomorphic to $K_{j,j}$; see the top part of Figure~\ref{fig:rim}. We call the added edges chords. The even-indexed vertices are independent and have degree two in $R$. Since the two neighbors of each even-indexed vertex lie in different sets $A_1,A_3$, and the odd-indexed vertices induce two disjoint complete bipartite graphs, $R$ is triangle-free.
	
	Suppose that $R$ is a component of $M-W$ for some graph $M$ and some set $W\subseteq V(M)$. Let $w_0,w_1,\ldots,w_j$ be distinct vertices of $W$, and put $Q=\{w_1,\ldots,w_j\}$. We assume that the edges between $V(R)$ and $W$ are precisely those joining each vertex of $A_0$ to $w_0$, each vertex of $A_2$ to every vertex of $Q$ except for the edge $v_{8j-2}w_1$, and $y$ to $w_1$; see the bottom part of Figure~\ref{fig:rim}. We refer to $R$ as the initial component. The rest of $M$ need not be specified at this stage.
	
	\begin{lemma}\label{lem:initial}
		Under the above assumptions, the component $R$ of $M-W$ joins $w_0$ and $w_1$ uniquely in $M$, and every other pair of vertices of $W$ that it joins is contained in $Q$. Furthermore, $|\bd_{M-w_0}D|\ge j+1$ for every $\varnothing\ne D\subseteq V(R)\setminus A_0$. The graph $R-(A_0\setminus\{v_0\})$ is bipartite, and its two classes can be labeled so that $v_0$ belongs to either prescribed class.
	\end{lemma}
	\begin{proof}
		Let $P$ be a Hamilton path of $R$, with $r$ even-indexed end-vertices. The sum of the degrees on $P$ over all $4j$ even-indexed vertices is $8j-r$. This sum counts precisely the rim edges of $P$, each once, so $P$ uses $(8j-1)-(8j-r)=r-1$ chords. In particular, $P$ cannot have two odd-indexed end-vertices. If $P$ has one even-indexed and one odd-indexed end-vertex, then it consists of the rim with one edge omitted. Since the only rim neighbor of $y$ in $A_0$ is $v_0$, the path $v_0v_1\cdots v_{8j-1}$ is the unique Hamilton path of $R$ with one end-vertex in $A_0$ and the other equal to $y$.
		
		If both end-vertices of $P$ are even-indexed, then $P$ uses exactly one chord and omits two rim edges, one incident with each end-vertex of the chord. Orient the rim according to increasing indices. The omitted edges must either both precede or both follow the corresponding end-vertices of the chord; otherwise the chord closes one of the two remaining rim segments into a cycle. Since the chord has both end-vertices in $A_1$ or both in $A_3$, the end-vertices of $P$ lie either both in $A_0$ or both in $A_2$. Thus no Hamilton path of $R$ has one end-vertex in $A_0$ and the other in $A_2$.
		
		A traversal of $R$ in $M$ with end-vertex $w_0$ restricts to a Hamilton path of $R$ with one end-vertex in $A_0$ and the other in $A_2\cup\{y\}$. By the preceding arguments, its restriction must be $v_0v_1\cdots v_{8j-1}$. Since $y$ has only the neighbor $w_1$ outside $R$, the traversal is necessarily $w_0v_0v_1\cdots v_{8j-1}w_1$, which exists by construction. All other traversals of $R$ have both end-vertices in $Q$.
		
		For the boundary assertion, let $\varnothing\ne D\subseteq V(R)\setminus A_0$. First suppose $D\cap A_2\ne\varnothing$. A vertex of $D\cap A_2$ has at least $j-1$ neighbors in $Q$, all outside $D$. Since $D$ avoids $A_0$, at least two rim vertices lie outside $D$. Every nonempty subset of a cycle whose complement has size at least two has at least two distinct neighbors outside the subset on the cycle. These neighbors are distinct from the vertices of $Q$. Hence $|\bd_{M-w_0}D|\ge (j-1)+2=j+1$.
		
		Otherwise $D$ consists only of odd-indexed vertices. Choose $s\in\{1,3\}$ such that $l=|D\cap A_s|\ge1$. If $D\cap A_s$ lies in one class of the complete bipartite graph $R[A_s]$, its neighbors in the other class give $j$ boundary vertices. If $D\cap A_s$ meets both classes, all $2j-l$ vertices of $A_s\setminus D$ belong to the boundary. In either case, the $l$ selected vertices have $2l$ distinct even-indexed neighbors on the rim, all outside $D$ and distinct from the counted vertices in $A_s$. Thus $|\bd_{M-w_0}D|\ge j+2l$ in the former case and $|\bd_{M-w_0}D|\ge 2j-l+2l$ in the latter case. Both bounds are at least $j+1$.
		
		For the last assertion, assign label $d\in\{0,1\}$ to each odd-indexed vertex $v_{4i+s}$ with $i\in I_d$ and $s\in\{1,3\}$, and assign label $1-d$ to $v_{4i+2}$ when $i\in I_d$. The chords and all rim edges remaining after deleting $A_0$ join vertices of different labels. Since $0,2j-1\in I_0$, the two neighbors $v_1,v_{8j-1}$ of $v_0$ have label $0$, so we assign label $1$ to $v_0$. This defines a bipartition of $R-(A_0\setminus\{v_0\})$. Interchanging the two labels allows either choice for $v_0$.
	\end{proof}
	
	\subsubsection{An auxiliary edge-colored graph}\label{subsec:colored}
	
	For distinct vertices $u,v$, we write $uv$ for the unordered pair $\{u,v\}$. Let $q\ge2$, and let $w_0,w_1,\ldots,w_{q+1}$ be distinct vertices. Put $z=w_{q+1}$ and $Q=\{w_1,\ldots,w_q\}$. Consider an auxiliary edge-colored multigraph on $\{w_0\}\cup Q\cup\{z\}$ with colors $0,1,\ldots,q$. Color $0$ permits the pairs
	\begin{equation}\label{eq:initial-pairs}
		\{w_0w_1\}\cup E(K_Q).
	\end{equation}
	For each $i\in[q]=\{1,\ldots,q\}$, put
	\begin{equation}\label{eq:ordinary-pairs}
		B_i=\begin{cases}\{w_{i+1},z\},&i<q,\\\{w_1,z\},&i=q,\end{cases}
	\end{equation}
	and let color $i$ permit every pair with one end-vertex in $\{w_0,w_i\}$ and the other in $B_i$. For each color, the multigraph has exactly one edge of that color for each permitted pair, and no other edges of that color. Edges of different colors are distinguished even if they have the same end-vertices. A path is called \emph{rainbow} if its edges have distinct colors.
	
	\begin{lemma}\label{lem:colored}
		The only rainbow Hamilton $w_0z$-path in this multigraph is
		\begin{equation}\label{eq:baseline}
			w_0,w_1,\ldots,w_q,z,
		\end{equation}
		with color $i$ on $w_iw_{i+1}$ for $0\le i\le q$.
	\end{lemma}
	\begin{proof}
		The path in \eqref{eq:baseline} with the stated colors exists by construction. To prove uniqueness, let $\sigma$ denote the cyclic successor on $[q]$. The edges of colors $1,\ldots,q$ within $Q$ form the cycle $w_1\to w_2\to\cdots\to w_q\to w_1$, with color $i$ on $w_iw_{\sigma(i)}$. The arrows specify the labels; the edges can be traversed in either direction. For $q=2$ the cycle consists of two parallel edges of distinct colors. Each color $i\in[q]$ also permits $w_iz$, $w_0w_{\sigma(i)}$ and $w_0z$. An edge $w_0z$ cannot occur in the required Hamilton path, since all vertices of $Q$ must be visited.
		
		The path has $q+1$ edges, so each color occurs exactly once. Color $0$ cannot occur last, because none of its pairs meets $z$. If it occurs first, the first edge is $w_0w_1$. Let $b$ be the last color, so the last edge is $w_bz$. The middle segment consists of the cycle on $Q$ with the edge of color $b$ removed. Its end-vertices are $w_b$ and $w_{\sigma(b)}$. Since the segment starts at $w_1$, we have $\sigma(b)=1$ and $b=q$. This forces \eqref{eq:baseline} with the stated colors.
		
		Suppose instead that color $0$ occurs in the middle segment. Let $a,b$ be the distinct first and last colors. The first and last edges are $w_0w_{\sigma(a)}$ and $w_bz$. The remaining edges of colors in $[q]$ form two vertex-disjoint paths obtained by deleting the edges of colors $a,b$ from the cycle on $Q$; a path may consist of a single vertex. The prescribed end-vertices $w_{\sigma(a)}$ and $w_b$ of the middle segment lie in the same path, namely the arc from $w_{\sigma(a)}$ to $w_b$ in the cyclic order. To join the two disjoint paths by a single edge of color $0$, one must use an end-vertex of each, leaving the two end-vertices of the resulting path in different original paths. This contradicts the prescribed end-vertices. If $\sigma(a)=b$, the middle segment already has coincident prescribed end-vertices, which is impossible. This excludes every other rainbow Hamilton $w_0z$-path.
	\end{proof}
	
	\begin{figure}[htbp]
		\centering
		\includegraphics[width=.98\linewidth]{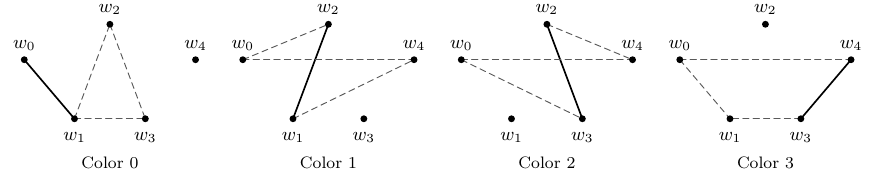}
		\caption{The permitted pairs of each color for $q=3$ and $z=w_4$. In each panel, the heavy edge is the pair used by that color in the unique rainbow Hamilton $w_0z$-path.}
		\label{fig:colored}
	\end{figure}
	
	\Needspace{16\baselineskip}
	\subsubsection{One step of the induction}\label{subsec:partial-lift}
	
	Let $(H,w,x,U)$ be an admissible rooted graph of level $j$ and order $h$. Fix a bipartition of $H-U$ with classes $C_0,C_1$, and suppose that $x\in C_c$, where $c\in\{0,1\}$. In one step of the construction we improve the boundary condition for the class containing the terminal, while preserving any additional boundary condition for the other class.
	
	\begin{proposition}\label{prop:partial-lift}
		From $(H,w,x,U)$ we can construct an admissible rooted graph $(H',w',x',U')$ of level $j$ and order
		\begin{equation}\label{eq:lift-order}
			L_j(h)=j\max\{1,j-2\}(h-1)+12j+1,
		\end{equation}
		with a bipartition of $H'-U'$ with classes $C'_0,C'_1$ such that the following properties hold.
		\begin{enumerate}[label=\textup{(\roman*)},leftmargin=2.5em]
			\item Every vertex in the copies used in the construction corresponding to a vertex of $C_d$ belongs to $C'_d$ for $d\in\{0,1\}$, and the class containing $x'$ can be prescribed.
			\item $H'$ satisfies $(\B_{j,C'_c})$.
			\item If $H$ satisfies $(\B_{j,C_{1-c}})$, then $H'$ satisfies $(\B_{j,C'_{1-c}})$.
			\item $H'[U']$ contains an edge.
		\end{enumerate}
	\end{proposition}
	
	\begin{proof}
		Set $t=\max\{1,j-2\}$ and apply Lemma~\ref{lem:amplify} with the classes ordered as $C_c,C_{1-c}$ to obtain the rooted graph $F=F_t$, with root $w_F$, terminal $x_F$ and protected set $U_F$. For $d\in\{0,1\}$, denote by $C_d(F)$ the class of $F-U_F$ corresponding to $C_d$ of $H-U$. In particular, $x_F\in C_c(F)$. Since $F$ satisfies $(\B_j)$ and $d_F(x_F)=t+1\ge j-1$, it satisfies $(\BB_j)$ by Lemma~\ref{lem:strengthen}. If $H$ satisfies $(\B_{j,C_{1-c}})$, then $F$ satisfies $(\B_{j,C_{1-c}(F)})$ by Lemma~\ref{lem:amplify}. Since $x_F\notin C_{1-c}(F)$, Lemma~\ref{lem:strengthen} also gives
		\begin{equation}\label{eq:extended-color-bound}
			|\bd_F D|\ge j+1-\chi_D(x_F)
		\end{equation}
		for every $D\subseteq V(F)\setminus U_F$ with $D\cap C_{1-c}(F)\ne\varnothing$.
		
		We now construct an auxiliary graph $M$ from the initial component and copies of $F$. Take $2j+2$ distinct vertices, which we call hubs, and let $W=\{w_0,w_1,\ldots,w_{j+1},p_1,\ldots,p_j\}$ be their set. Write $z=w_{j+1}$ and $[j]=\{1,\ldots,j\}$. Join $w_0$ to every other hub, and add no edges between any two of the other hubs. Add the initial component $R$ of Section~\ref{subsec:rim}, with exactly the specified attachments to $w_0,w_1,\ldots,w_j$.
		
		For each $i\in[j]$, add a vertex $a_i$ adjacent to $w_0,w_i,p_i$ and a copy $F_i$ of $F$, whose root, terminal and protected set are denoted by $w_{F_i},x_{F_i},U_{F_i}$, respectively. For $d\in\{0,1\}$, let $C_d(F_i)$ be the class of $F_i-U_{F_i}$ corresponding to $C_d(F)$. Attach $F_i$ to the hubs by the edges
		\begin{equation}\label{eq:attachments}
			p_i w_{F_i},\qquad w_0u\ (u\in U_{F_i}),\qquad r_i x_{F_i},\qquad s_i v\ (v\in C_c(F_i)),
		\end{equation}
		where
		\[
		r_i=w_{i+1},\qquad s_i=\begin{cases}z,&i<j,\\w_1,&i=j.\end{cases}
		\]
		The hub set $W$, the vertex set of $R$, the vertices $a_1,\ldots,a_j$ and the vertex sets of the copies $F_1,\ldots,F_j$ are pairwise disjoint, and there are no further edges. This defines $M$; Figure~\ref{fig:attachment} illustrates the attachments for one index $i$. In particular, $R$ is a component of $M-W$ and satisfies the assumptions of Lemma~\ref{lem:initial}.
		
		\begin{figure}[htbp]
			\centering
			\includegraphics[width=.96\linewidth]{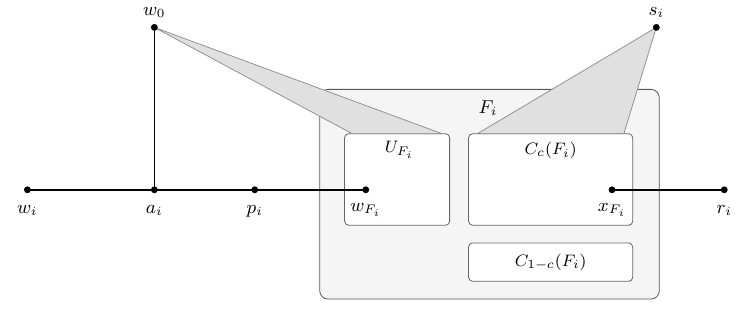}
			\caption{The singleton $a_i$, the private hub $p_i$, and the copy $F_i$ in one step of the induction. The fans from $w_0$ and $s_i$ indicate adjacency to all vertices of $U_{F_i}$ and of the class $C_c(F_i)$, respectively. The terminal $x_{F_i}$ belongs to $C_c(F_i)$. Edges within $F_i$ and the edges between $w_0$ and the other hubs are omitted.}
			\label{fig:attachment}
		\end{figure}
		
		We claim that precisely one Hamilton cycle of $M$ contains the edge $w_0z$. The components of $M-W$ are $R$, the $j$ singletons on $a_1,\ldots,a_j$ and the $j$ copies $F_1,\ldots,F_j$. In particular, $M-W$ has $2j+1=|W|-1$ components. By Lemma~\ref{lem:count}(ii), any Hamilton cycle containing $w_0z$ traverses each of these components exactly once and uses no other edge within $W$. Since the only neighbors of $p_i$ outside $W$ are $a_i$ and $w_{F_i}$, both edges from $p_i$ to these vertices must be used. Thus the traversal of the singleton on $a_i$ and that of $F_i$ occur consecutively through $p_i$.
		
		The end-vertex of this combined passage at the singleton side is either $w_0$ or $w_i$. The traversal of $F_i$ in $M$ from $p_i$ starts with $p_iw_{F_i}$ and restricts to a Hamilton path of $F_i$ starting at $w_{F_i}$. By $(\mathrm{P2})$ for $F_i$, this traversal cannot end at $w_0$, so its other end-vertex is $r_i$ or $s_i$. By $(\mathrm{P1})$ and the fact that $x_{F_i}$ is the only neighbor of $r_i$ in $F_i$, there is exactly one $p_ir_i$-traversal of $F_i$ in $M$. Consequently, the pair of end-vertices of the combined passage is among the pairs permitted by color $i$ in \eqref{eq:ordinary-pairs}, with $q=j$.
		
		By Lemma~\ref{lem:initial}, the pair of end-vertices of the traversal of $R$ in $M$ is permitted by color $0$ in \eqref{eq:initial-pairs}. Delete $w_0z$ from the Hamilton cycle of $M$, replace the traversal of $R$ by the edge of color $0$ with the same end-vertices, and replace each of the $j$ combined passages by the edge of color $i$ with the same end-vertices. The resulting path is a rainbow Hamilton $w_0z$-path in the auxiliary multigraph of Section~\ref{subsec:colored} with $q=j$. By Lemma~\ref{lem:colored}, it must be \eqref{eq:baseline}, with the prescribed colors.
		
		Each passage corresponding to an edge of this rainbow path exists and is unique: by Lemma~\ref{lem:initial} the edge $w_0w_1$ of color $0$ corresponds to the unique $w_0w_1$-traversal of $R$, and the edge $w_iw_{i+1}$ of color $i$ corresponds to the path $w_i a_i p_i$ followed by the unique $p_ir_i$-traversal of $F_i$, where $r_i=w_{i+1}$. Expanding these edges into their respective paths and adding $w_0z$ yields a Hamilton cycle of $M$. The uniqueness of the rainbow path and the passages proves the claim.
		
		Define
		\[
		H'=M-w_0,\qquad w'=z,\qquad x'=v_0,\qquad
		U'=N_M(w_0)\setminus\{x'\}.
		\]
		The set $U'$ comprises all surviving hubs, the vertices $a_i$, the protected sets of the copies $F_i$, and the vertices of $A_0\setminus\{v_0\}$ in the initial component. In particular $w'\in U'$. The unique Hamilton cycle of $M$ containing $w_0z$ also contains $w_0v_0$. Since any Hamilton path in $H'$ from $w'$ to a neighbor of $w_0$ other than $w'$ can be closed through $w_0$, the claim proves $(\mathrm{P1})$ and $(\mathrm{P2})$. The terminal $v_0$ has degree two in $H'$.
		
		We verify triangle-freeness and the two bipartitions before considering the boundary conditions. In $H'=M-w_0$, the surviving hubs form an independent set. Each $a_i$ has only two neighbors $w_i,p_i$, both hubs. The graphs $F_i$ and $R$ are triangle-free, and there are no edges between distinct components of $M-W$. A triangle involving one hub and two vertices of $F_i$ is impossible, since every surviving hub has as its neighbors in $F_i$ either a single vertex, an independent class $C_c(F_i)$ or the empty set. A triangle involving one hub and two vertices of $R$ is also impossible: the neighbors of $w_1$ in $R$ form the independent set $(A_2\setminus\{v_{8j-2}\})\cup\{y\}$, and each of $w_2,\ldots,w_j$ has the independent set $A_2$ as its neighborhood in $R$. All other surviving hubs have no neighbors in $R$. Thus $H'$ is triangle-free.
		
		In $H'[U']$, assign one class label to every surviving hub and the other to each $a_i$. For each $i\in[j]$, choose a bipartition of $F_i[U_{F_i}]$ with labels so that $w_{F_i}$ has the opposite label to $p_i$. The vertices of $A_0\setminus\{v_0\}$ are isolated in $H'[U']$ and can be assigned either label. The only edges between these parts in $H'[U']$ are $w_i a_i$, $p_i a_i$ and $p_iw_{F_i}$ for $i\in[j]$. Hence $H'[U']$ is bipartite and contains an edge, for instance $a_1p_1$, proving (iv).
		
		The graph $H'-U'$ is the disjoint union of $R-(A_0\setminus\{v_0\})$ and the graphs $F_i-U_{F_i}$ for $i\in[j]$. By Lemma~\ref{lem:initial}, we may choose a bipartition of $R-(A_0\setminus\{v_0\})$ with classes $R_0,R_1$ labeled so that $v_0$ belongs to either prescribed class. Set $C'_d=R_d\cup\bigcup_{i\in[j]}C_d(F_i)$ for $d\in\{0,1\}$. These two sets form a bipartition of $H'-U'$ that preserves the labels inherited from $H$ and allows the prescribed class for $x'=v_0$. This proves (i).
		
		We next verify the boundary conditions. Let $\varnothing\ne D\subseteq V(H')\setminus(U'\cup\{x'\})$, and put $D_R=D\cap V(R)$ and $D_i=D\cap V(F_i)$ for $i\in[j]$. Since the surviving hubs and all the vertices $a_i$ are protected, $D$ is the disjoint union of $D_R,D_1,\ldots,D_j$. If $D_R\ne\varnothing$, then $D_R\subseteq V(R)\setminus A_0$. Since every neighbor of $D_R$ in $H'$ outside $R$ belongs to $W\setminus\{w_0\}\subseteq U'$, we have $\bd_{H'}D_R\subseteq\bd_{H'}D$. As $H'=M-w_0$, Lemma~\ref{lem:initial} implies that $|\bd_{H'}D|\ge|\bd_{H'}D_R|\ge j+1$.
		
		For any $i\in[j]$ with $D_i\ne\varnothing$, we have $D_i\subseteq V(F_i)\setminus U_{F_i}$ and $\bd_{F_i}D_i\subseteq\bd_{H'}D$. By $(\BB_j)$, $|\bd_{F_i}D_i|\ge j-\chi_{D_i}(x_{F_i})$. If $x_{F_i}\in D_i$, then $r_i$ is an additional boundary vertex of $D$ in $H'$. If $D_i\cap C_c(F_i)\ne\varnothing$, then $s_i$ is another boundary vertex. The two hubs are distinct, protected and outside $F_i$. Consequently, $|\bd_{H'}D|\ge j$, with the stronger bound $|\bd_{H'}D|\ge j+1$ whenever $D_i\cap C_c(F_i)\ne\varnothing$. If $H$ satisfies $(\B_{j,C_{1-c}})$ and $D_i\cap C_{1-c}(F_i)\ne\varnothing$, then \eqref{eq:extended-color-bound} applied to this copy, together with the attachment at $r_i$ if $x_{F_i}\in D_i$, gives $|\bd_{H'}D|\ge j+1$ as well.
		
		Since at least one of $D_R,D_1,\ldots,D_j$ is nonempty, these estimates prove $(\B_j)$ for $H'$. If $D\cap C'_c\ne\varnothing$, then either $D_R$ is nonempty or some $D_i$ meets $C_c(F_i)$; in either case the bound is at least $j+1$, proving (ii). Similarly, if $H$ satisfies $(\B_{j,C_{1-c}})$ and $D\cap C'_{1-c}\ne\varnothing$, then the corresponding estimates give $|\bd_{H'}D|\ge j+1$, proving (iii).
		
		Finally, the order of $H'$ is
		\[
		(2j+1)+j+8j+j\bigl(t(h-1)+1\bigr)
		=j t(h-1)+12j+1.
		\]
		This is \eqref{eq:lift-order} and completes the proof.
	\end{proof}
	
	\Needspace{7\baselineskip}
	\subsubsection{Completing the inductive step}
	
	\begin{proposition}\label{prop:lift}
		For each integer $k\ge2$, there is an admissible rooted graph $H_k$ of level $k$ and order $h_k$, where
		\begin{equation}\label{eq:recurrence}
			h_2=4,\qquad h_{j+1}=L_j\bigl(L_j(h_j)\bigr)\quad(j\ge2),
		\end{equation}
		and $L_j$ is defined in \eqref{eq:lift-order}. Moreover, for $k\ge3$, the subgraph of $H_k$ induced by its protected vertices contains an edge.
	\end{proposition}
	\begin{proof}
		The four-cycle in Section~\ref{sec:prelim} is an admissible rooted graph of level two. Suppose now that $H_j$ is an admissible rooted graph of level $j$, and label the bipartition of its unprotected induced subgraph so that the terminal belongs to $C_0$. Apply Proposition~\ref{prop:partial-lift} with $c=0$, obtaining an admissible rooted graph $H'$ of level $j$ with classes $C'_0,C'_1$ and with the new terminal in $C'_1$. By (ii), $H'$ satisfies $(\B_{j,C'_0})$.
		
		Apply the proposition to $H'$ with $c=1$. The resulting admissible rooted graph $H''$ of level $j$, with classes $C''_0,C''_1$, satisfies both $(\B_{j,C''_1})$ and $(\B_{j,C''_0})$ by (ii) and (iii), respectively. Every nonempty set of vertices avoiding its protected vertices and its terminal meets at least one of these classes, so $H''$ satisfies $(\B_{j+1})$. Thus $H''$ is admissible at level $j+1$ and can serve as $H_{j+1}$. The order follows from two applications of \eqref{eq:lift-order}, and the assertion about the protected induced subgraph follows from (iv).
	\end{proof}
	
	\subsection{Completing the construction}\label{sec:closure}
	
	We now use the rooted graphs to construct the graphs of Theorem~\ref{thm:allk-trianglefree}. The case $k=2$ follows immediately by taking a cycle of order at least four. Assume henceforth that $k\ge3$. Apply Lemma~\ref{lem:amplify} with $t=k-2$ to the graph $H_k$ of Proposition~\ref{prop:lift}. Let $F$ be the resulting rooted graph, with root $w$, terminal $x$ and protected set $U$. Its order is
	\[
	a_k=(k-2)(h_k-1)+1,
	\]
	and its terminal has degree $k-1$. Lemma~\ref{lem:strengthen} implies that $F$ satisfies $(\BB_k)$. Choose a bipartition of $F[U]$ with classes $U^0,U^1$, where $w\in U^0$. Both classes are nonempty, since $F[U]$ contains an edge by Proposition~\ref{prop:lift} and Lemma~\ref{lem:amplify}.
	
\begin{figure}[htbp]
		\centering
		\includegraphics[width=.97\linewidth]{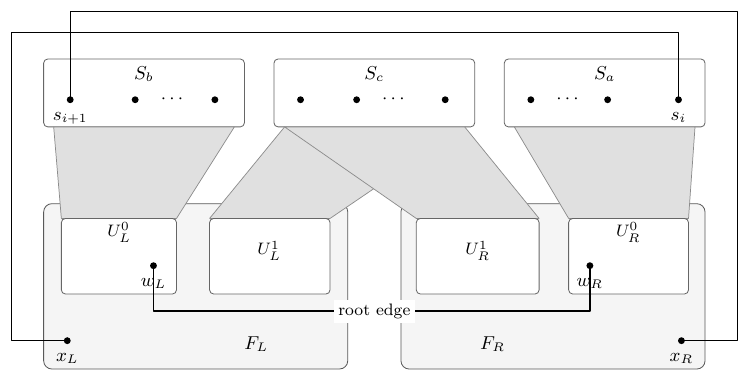}
		\caption{One of the $3k$ components of $G-S$. The classes $S_a,S_b,S_c$ are independent sets of size $k$. Each fan represents all edges between its indicated sets; the terminal attachments are the single edges $x_Ls_i$ and $x_Rs_{i+1}$. The only edge between the two copies is $w_Lw_R$.}
		\label{fig:closure}
	\end{figure}

	Take an independent set $S=\{s_0,s_1,\ldots,s_{3k-1}\}$ of $3k$ vertices, and partition it into three sets
	\[
	S_d=\{s_i:i\equiv d\pmod3\}\quad(d=0,1,2).
	\]
	Each set has size $k$. For each $i\in\{0,\ldots,3k-1\}$, with indices of the vertices of $S$ taken modulo $3k$, take two disjoint copies $F_L,F_R$ of $F$, using subscripts $L,R$ for the corresponding vertices and protected classes. Join their roots by an edge, and attach their terminals $x_L,x_R$ to $s_i,s_{i+1}$, respectively. Let $a,b\in\{0,1,2\}$ be the distinct indices for which $s_i\in S_a$ and $s_{i+1}\in S_b$, and let $c$ be the remaining index. Join the vertices of $U_L^0$ to all of $S_b$, the vertices of $U_R^0$ to all of $S_a$, and the vertices of $U_L^1\cup U_R^1$ to all of $S_c$. Denote by $Q_i$ the graph consisting of the two copies and the edge $w_Lw_R$. All the copies and $S$ are pairwise disjoint, and there are no further edges. Let $G$ be the resulting graph. Since each copy of $F$ is connected, the components of $G-S$ are precisely $Q_0,\ldots,Q_{3k-1}$; see Figure~\ref{fig:closure}.
	
	The graph $G$ is triangle-free. Indeed, no triangle lies entirely in $G-S$, since the copies of $F$ are triangle-free and the edge between two copies is a bridge in their component. As $S$ is independent, any other triangle would consist of a vertex of $S$ and two adjacent vertices of a component. Adjacent protected vertices in a copy belong to different classes of its bipartition and have disjoint neighborhoods in $S$. In either copy the terminal attaches to a class of $S$ to which no protected vertex of that copy is adjacent. Finally, the two roots of the component attach to the distinct classes $S_b$ and $S_a$. These exhaust the possible edges of a triangle meeting $S$.
	
	By Lemma~\ref{lem:count}(i), every Hamilton cycle of $G$ traverses each component of $G-S$ exactly once. Consider a traversal of $Q_i$ in $G$. Its restriction to $Q_i$ is a Hamilton path of $Q_i$ and must use the bridge $w_Lw_R$. It therefore has one end-vertex in each copy of $F$, and its restriction to either copy is a Hamilton path from the root to a vertex adjacent to $S$. The path conditions exclude all protected end-vertices and ensure that the Hamilton path from the root to the terminal is unique in each copy. Since the only neighbors of the two terminals in $S$ are $s_i$ and $s_{i+1}$, respectively, $Q_i$ joins $s_i$ and $s_{i+1}$ uniquely in $G$ and joins no other pair of vertices of $S$. The resulting cyclic order on $S$ is forced. Expanding this cyclic order by the unique traversals of the components $Q_i$ yields the only Hamilton cycle of $G$.
	
	To establish connectivity, we first show that
	\begin{equation}\label{eq:outer-boundary}
		|\bd_G D|\ge k
		\qquad\text{for every }\varnothing\ne D\subseteq V(Q_i),\quad
		0\le i<3k.
	\end{equation}
	If $D$ contains a protected vertex of either copy, then $\bd_G D$ contains one of the sets $S_0,S_1,S_2$, each of size $k$. Otherwise choose $J\in\{F_L,F_R\}$ such that $D_J=D\cap V(J)\ne\varnothing$. Denote the terminal of $J$ by $x_J$. Since $D_J$ avoids the protected vertices of $J$, condition $(\BB_k)$ gives $|\bd_J D_J|\ge k-\chi_{D_J}(x_J)$. As $\bd_J D_J\subseteq\bd_G D$, this suffices if $x_J\notin D_J$. If $x_J\in D_J$, its neighbor in $S$ provides one further boundary vertex, proving \eqref{eq:outer-boundary}.
	
	Now delete any set $T$ of fewer than $k$ vertices. There is at least one component $Q_i$ of $G-S$ disjoint from $T$, since there are $3k$ such components. Every vertex of $S$ has a neighbor in that component: the nonempty protected classes in its two copies have fans to all three classes of $S$. Thus the surviving vertices of $S$ lie in one component of $G-T$. Any other component of $G-T$ would have a nonempty vertex set $D$ contained within a single $Q_i$, with $\bd_G D\subseteq T$, contradicting \eqref{eq:outer-boundary}. This proves $k$-connectivity. Every terminal has degree exactly $k$, since its degree in $F$ is $k-1$ and it has one neighbor in $S$. Hence $\kappa(G)=\delta(G)=k$. The order of $G$ is
	\begin{equation}\label{eq:final-order}
		N_k=3k(2a_k+1)=3k\bigl(2(k-2)(h_k-1)+3\bigr).
	\end{equation}
	
	\subsubsection*{Increasing the order}
	For any integer $m\ge1$, we can enlarge $G$ by $m$ vertices while preserving all the required properties. Replace one root edge $w_Lw_R$ by a path with $m$ new internal vertices. Join each new vertex to all vertices of one of the classes $S_0,S_1,S_2$, choosing the classes so that consecutive vertices along the entire path, including the two roots, attach to different classes. Such a choice is possible with three classes for every $m$: choose the class of each successive internal vertex different from the preceding class, and at the last internal vertex avoid also the class of $w_R$. Let $\widetilde G$ be the modified graph. It is still triangle-free, since consecutive vertices of the new path have disjoint neighborhoods in $S$.
	
	The components of $\widetilde G-S$ are the original components of $G-S$ except that one has been enlarged by the new path vertices. Denote the enlarged component by $\widetilde Q_i$, where $Q_i$ was the original component. By Lemma~\ref{lem:count}(i), every Hamilton cycle of $\widetilde G$ traverses each component exactly once. Every new path vertex is a cutvertex of $\widetilde Q_i$, so none can be an end-vertex of a Hamilton path of $\widetilde Q_i$. Such a Hamilton path must have one end-vertex in each old copy and use the entire joining path. The previous uniqueness argument therefore shows that $\widetilde Q_i$ joins only $s_i$ and $s_{i+1}$ in $\widetilde G$, and does so uniquely. The traversals of all other components are unchanged. Hence $\widetilde G$ is uniquely hamiltonian.
	
	For connectivity, let $\varnothing\ne D\subseteq V(\widetilde Q_i)$. If $D$ contains a new vertex, then $\bd_{\widetilde G}D$ contains one of the sets $S_0,S_1,S_2$ and has size at least $k$. Otherwise the proof of \eqref{eq:outer-boundary} still applies to $D$, since it used only the edges from the protected vertices to $S$, the boundaries within the copies of $F$ and the terminal attachments, all of which are unchanged. Thus $|\bd_{\widetilde G}D|\ge k$, and the same bound holds for nonempty subsets of every unchanged component. After deleting fewer than $k$ vertices, at least one of the $3k-1$ unchanged components is disjoint from the deleted set and connects all surviving vertices of $S$. The preceding connectivity argument therefore applies to $\widetilde G$. Every old terminal still has degree $k$, so $\kappa(\widetilde G)=\delta(\widetilde G)=k$. This completes the proof of Theorem~\ref{thm:allk-trianglefree}, with $N_2=4$ and $N_k$ as in \eqref{eq:final-order} for $k\ge3$.
	
	\subsection{Order bounds}\label{sec:orders}
	
	We derive the lower bound in \eqref{eq:lower-bound} directly from the construction of Theorem~\ref{thm:allk-trianglefree}. Combining \eqref{eq:lift-order} and \eqref{eq:recurrence} yields
	\begin{equation}\label{eq:order-recurrence}
		h_{j+1}-1=c_j^2(h_j-1)+12j(c_j+1),
		\qquad c_j=j\max\{1,j-2\}.
	\end{equation}
	Starting with $h_2=4$, the recurrence gives $h_3=85$, $h_4=901$ and $h_5=58\,033$. The corresponding thresholds are $N_2=4$, $N_3=1\,539$, $N_4=43\,236$ and $N_5=5\,222\,925$.
	
	For $k\ge3$, put $P_k=\prod_{j=2}^{k-1}c_j$. Then
	\[
	P_k=(k-1)!(k-3)!.
	\]
	With $P_2=1$, divide \eqref{eq:order-recurrence} by $P_{j+1}^2$ and sum to obtain
	\[
	\frac{h_k-1}{P_k^2}
	=3+\sum_{j=2}^{k-1}\frac{12j(c_j+1)}{P_{j+1}^2}.
	\]
	The sum is bounded, since its positive summands decrease factorially. Consequently $h_k=\Theta(P_k^2)$, and Stirling's formula together with \eqref{eq:final-order} implies
	\begin{equation}\label{eq:asymptotic}
		\log N_k=4k\log k+O(k).
	\end{equation}
	For each sufficiently large integer $n$, choose the largest $k$ such that $N_k\le n$. Then $N_k\le n<N_{k+1}$, and \eqref{eq:asymptotic} implies
	\[
	k=\left(\frac14+o(1)\right)\frac{\log n}{\log\log n}.
	\]
	By Theorem~\ref{thm:allk-trianglefree}, there is a triangle-free uniquely hamiltonian graph $G$ of order $n$ with $\kappa(G)=\delta(G)=k$. This proves \eqref{eq:lower-bound}. It remains an interesting question whether the lower bound can be improved to order $\log n$ for minimum degree, or even for vertex connectivity.

	\section{Planar uniquely hamiltonian graphs}\label{sec:planar}
	
	We prove Theorem~\ref{thm:planar-edge} by finding a second Hamilton cycle through a prescribed edge whenever every other vertex has degree at least three. The argument combines a correspondence between facial edge assignments and Hamilton cycles with a parity lemma for indexed cycles of labels.
	
	\subsection{The fixed-edge formulation}\label{subsec:planar-formulation}
	
	Corollary~\ref{cor:bondy-jackson} shows that Theorem~\ref{thm:planar-edge} implies Conjecture~\ref{conj:bondy-jackson}. We first verify the converse. Suppose that a planar graph $G$ has exactly one Hamilton cycle $H$ containing an edge $st$, and that every vertex outside $\{s,t\}$ has degree at least three. We will obtain a planar uniquely hamiltonian graph with exactly one vertex of degree two.
	
	If neither $s$ nor $t$ has degree two, subdivide $st$ once. The resulting graph has exactly one vertex of degree two, and every Hamilton cycle in it traverses the subdivided edge and contracts uniquely to a Hamilton cycle of $G$ containing $st$. If exactly one of $s,t$ has degree two, then every Hamilton cycle of $G$ contains $st$, so $G$ itself has the required properties.
	
	Finally, suppose that both $s$ and $t$ have degree two, and let $a,s,t,b$ occur consecutively on $H$. The degree assumption on the other vertices excludes a triangle, so $|V(H)|\ge4$ and $a\ne b$. Delete $s$ and replace the path $ast$ by the edge $at$. Since the only neighbors of $t$ in $G$ are $s$ and $b$, the edge $at$ was not already present. The resulting graph is therefore simple and planar, and $t$ is its only vertex of degree two. Every Hamilton cycle in it uses $at$ and expands uniquely to a Hamilton cycle of $G$ containing $st$. Thus all three cases contradict Conjecture~\ref{conj:bondy-jackson}, proving the equivalence.
	
	The proof below constructs an even family of Hamilton cycles through a prescribed edge, including a given cycle. The total number of such cycles need not be even. For example, consider the wheel obtained by joining a new vertex to all vertices of a $4$-cycle. Each Hamilton cycle replaces one rim edge by a path of length two through the new vertex. Consequently, each rim edge belongs to exactly three Hamilton cycles.
	
	\subsection{Faces and complementary edges}\label{subsec:planar-faces}
	
	We regard a plane graph as embedded in the sphere. Let $e$ be an edge of a plane graph $G$ that lies on a cycle. The two faces incident with $e$ are distinct; we call them the \emph{root faces} and write $\cF$ for the set of all other faces. A \emph{$2$-factor} is a spanning subgraph in which every vertex has degree two, so its components are pairwise vertex-disjoint cycles.
	
	\begin{lemma}\label{lem:planar-faces}
		Let $F$ be a $2$-factor of a connected plane graph $G$, let $e\in E(F)$, and define $\cF$ with respect to $e$. There is a bijection
		\[
		p\colon\cF\longrightarrow E(G)\setminus E(F)
		\]
		such that $p(f)$ is a boundary edge of $f$ for every $f\in\cF$ if and only if $F$ is a Hamilton cycle. If such a bijection exists, it is unique.
	\end{lemma}
	
	\begin{proof}
		First suppose that $F$ is a Hamilton cycle. Since every vertex lies on $F$, each of the two disks bounded by $F$ is subdivided by internally disjoint chords. In particular, every face is bounded by a cycle. In either disk, form a graph whose vertices are the faces and whose edges correspond to chords separating incident faces. This graph is a tree: inserting a chord splits one polygon into two, replacing one vertex of the face graph by two adjacent vertices and distributing its incident edges between them, which preserves the tree property.
		
		Root each tree at the root face in its disk. For every nonroot face $f$, let $p(f)$ be the chord separating $f$ from its parent. Each chord is chosen exactly once, by the face farther from the root. This gives the required bijection. For uniqueness, a nonroot leaf must choose its only incident chord. Once the children of a nonroot face have chosen their chords, the only available chord on its boundary is the one leading to its parent. Proceeding towards the root determines the whole assignment.
		
		Conversely, suppose that such a bijection exists and that $F$ has more than one component. Let $F_0$ be the component containing $e$. For every other component, choose the closed disk it bounds on the side not containing $F_0$, and let $\Delta$ be one of these disks minimal with respect to inclusion. There is no vertex of $G$ in the interior of $\Delta$. Otherwise, since $F$ spans $G$, the component of $F$ containing that vertex would lie entirely in the interior and bound a smaller such disk.
		
		Let $r$ be the number of edges drawn in the interior of $\Delta$ apart from their end-vertices. These edges are chords of its boundary cycle and divide $\Delta$ into $r+1$ faces of $G$. All these faces belong to $\cF$, since $e$ lies outside $\Delta$. The edges of the boundary cycle belong to $F$ and are unavailable to the assignment. We would therefore have to assign distinct edges to $r+1$ faces using only the $r$ chords, a contradiction.
	\end{proof}
	
	We will use this lemma twice. The given Hamilton cycle supplies a reference assignment of its complementary edges to the nonroot faces. A different assignment whose deletion leaves a $2$-factor then supplies a different Hamilton cycle.
	
	\subsection{A parity lemma for edge selections}\label{subsec:planar-parity}
	
	Let $\Lambda$ be a set of $2k$ labels, where $k\ge1$, and let $Q_1,\ldots,Q_k$ be simple cycles with vertex sets contained in $\Lambda$. The cycles may share vertices and edges and are distinguished by their indices. A \emph{selection} is a tuple $(e_1,\ldots,e_k)$ with $e_i\in E(Q_i)$ for each $i$. It is \emph{perfect} if every label occurs exactly once among the $2k$ end-vertices of the selected edges. Occurrences are counted with multiplicity, even when two selected edges coincide.
	
	\Needspace{5\baselineskip}
	\begin{lemma}\label{lem:planar-parity}
		The number of perfect selections is even.
	\end{lemma}
	
	\begin{proof}
		Fix a label $\zeta\in\Lambda$. Form an auxiliary graph $L$ whose vertices are the selections in which every label other than $\zeta$ occurs at least once. Since there are $2k$ occurrences, each such selection is either perfect, or it misses $\zeta$ and has precisely one label occurring twice, with each of the remaining $2k-2$ labels occurring once.
		
		At a perfect selection, choose the occurrence of $\zeta$. At an imperfect selection, choose either occurrence of the repeated label. Suppose that the chosen occurrence is $\alpha$ on the selected edge $\alpha\beta$ of $Q_i$. Replace this edge by the other edge $\beta\alpha'$ of $Q_i$ incident with $\beta$, leaving all other choices unchanged. Two selections are adjacent in $L$ if one is obtained from the other by this replacement.
		
		After setting aside the chosen occurrence of $\alpha$, the remaining occurrences give every label except $\zeta$ exactly once. The replacement introduces the occurrence of $\alpha'$. If $\alpha'=\zeta$, the new selection is perfect; otherwise, $\alpha'$ is its repeated label. Thus the new selection is again a vertex of $L$, and choosing the new occurrence of $\alpha'$ reverses the move.
		
		Each replacement changes the selection because $Q_i$ is a simple cycle. Moreover, the two occurrences of a repeated label belong to different indexed cycles, since a selected edge has distinct end-vertices. The two possible replacements therefore change different coordinates of the tuple and give different neighbors. It follows that every perfect selection has degree one in $L$, while every other vertex has degree two. The handshaking lemma proves the assertion.
	\end{proof}
	
	The component of $L$ containing a perfect selection is a path, since $L$ is finite and has maximum degree two. Its other end is a different perfect selection. We will use this observation to obtain a second Hamilton cycle.
	
	\subsection{A second Hamilton cycle through the prescribed edge}\label{subsec:planar-proof}
	
	\begin{proof}[Proof of Theorem~\ref{thm:planar-edge}]
		Let $H$ be a Hamilton cycle of $G$ containing $e=st$, and suppose that every vertex outside $\{s,t\}$ has degree at least three. We will find a Hamilton cycle distinct from $H$ that also contains $e$.
		
		\emph{Pruning the chords.} Call the edges outside $H$ its \emph{chords}. Repeatedly delete a chord whose two end-vertices both have degree at least four in the current graph, until no such chord remains. Each deletion preserves $H$ and the degree assumption. It suffices to find the required cycle in the resulting graph, which we continue to denote by $G$. Every remaining chord has an end-vertex of degree at most three, and each of its end-vertices is incident with two edges of $H$. Hence
		\begin{equation}\label{eq:planar-pruning}
			\text{every chord of }H\text{ has an end-vertex of degree three.}
		\end{equation}
		
		\emph{The reference assignment.} Fix a plane embedding of $G$, and define the root faces and $\cF$ with respect to $e$. Lemma~\ref{lem:planar-faces} gives a unique bijection $p$ from $\cF$ to the chords such that $p(f)$ is a boundary edge of $f$. We call $p(f)$ the \emph{reference edge} of $f$. Put $k=|\cF|$. There is a vertex outside $\{s,t\}$, and its degree is at least three, so it is incident with a chord. Thus $k\ge1$.
		
		To obtain a second assignment whose deletion leaves a $2$-factor, we must select exactly $d_G(v)-2$ edges incident with each vertex $v$. We will use that many distinct labels at $v$ to enforce this condition. The labels must also prevent two faces from choosing the same original edge.
		
		\emph{Labeling the corners.} For $f\in\cF$ and $v\in V(G)$ on its boundary, call the incidence $(v,f)$ a \emph{corner} at $v$. Each facial boundary is a cycle, as observed in the proof of Lemma~\ref{lem:planar-faces}. For each $f\in\cF$, mark the two corners at the end-vertices of $p(f)$, and give the $2k$ marked corners pairwise distinct labels from a set $\Lambda$. Since each chord is the reference edge of exactly one face, there are precisely $d_G(v)-2$ marked corners at each vertex $v$.
		
		If $d_G(v)=2$, then $v\in\{s,t\}$, and its two incident faces are the root faces. Thus it has no corner requiring a label. Every other vertex has at least one marked corner.
		
		Orient $H$ in either direction. At each vertex $v$ with a marked corner, let $vw$ be the edge of $H$ directed from $v$ to its successor. Choose a marked corner at $v$ in a face incident with $vw$ whenever possible, choosing either one if there are two. Otherwise, choose any marked corner at $v$. Copy its label to all unmarked corners at $v$. Copying a label does not mark the receiving corner.
		
		\begin{claim}\label{cl:planar-agreement}
			Let $uv$ be an edge incident with distinct faces $f,g\in\cF$. At one or both of $u$ and $v$, the corners belonging to $f$ and $g$ have the same label.
		\end{claim}
		
		\begin{proof}
			If $uv$ is a chord, then by~\eqref{eq:planar-pruning} one of its end-vertices has degree three. There is only one marked corner at that vertex, so all its corners have the same label.
			
			Suppose instead that $uv\in E(H)$, and label its end-vertices so that $H$ is directed from $u$ to $v$. If $(u,f)$ and $(u,g)$ have different labels, both corners must be marked. Indeed, if neither were marked, both would receive the same copied label. If just one were marked, its label would be copied to the other because $uv$ is the outgoing edge at $u$.
			
			Thus both $p(f)$ and $p(g)$ are incident with $u$. Neither can be incident with $v$, since $G$ is simple and $uv\in E(H)$. Consequently, $(v,f)$ and $(v,g)$ are both unmarked and receive the same label. This proves the claim.
		\end{proof}
		
		\emph{A second selection.} Read the corner labels in cyclic order on each face $f\in\cF$ to obtain a cycle $Q_f$. The labels are distinct within that face, because its boundary is a cycle and different vertices have disjoint sets of labels. Each edge of $Q_f$ corresponds to a unique boundary edge of $f$. The face index distinguishes the cycles even when they have an edge in common. In the auxiliary graph of Lemma~\ref{lem:planar-parity}, different faces may choose the same original edge; the claim will exclude this for perfect selections.
		
		The reference edges give a perfect selection in the $k$ cycles $Q_f$, since their end-vertices correspond precisely to the $2k$ marked corners. By Lemma~\ref{lem:planar-parity}, there is a different perfect selection. Let $q(f)$ be the original boundary edge corresponding to its choice in $Q_f$, and put
		\[
		E_0=\{q(f):f\in\cF\}.
		\]
		If $q(f)=q(g)$ for distinct faces $f,g$, Claim~\ref{cl:planar-agreement} implies that the selection uses some label twice. Hence $q$ is injective. For every vertex $v$, each of its $d_G(v)-2$ labels is used exactly once, and none occurs at another vertex. Consequently, exactly $d_G(v)-2$ edges of $E_0$ are incident with $v$.
		
		It follows that $F=G-E_0$ is a $2$-factor. Moreover, $e\in E(F)$, since neither face incident with $e$ belongs to $\cF$. The map $q$ is a bijection from $\cF$ to $E(G)\setminus E(F)$ assigning a boundary edge to each face. By Lemma~\ref{lem:planar-faces}, $F$ is a Hamilton cycle. If $F=H$, the uniqueness assertion of the same lemma gives $q=p$, contrary to the choice of a different selection. Thus $F$ is the required second Hamilton cycle.
	\end{proof}
	
	\begin{remark}\label{rem:planar-smith}
		In the preceding proof, different perfect selections yield different Hamilton cycles by the uniqueness in Lemma~\ref{lem:planar-faces}. If $G$ is cubic, no chord is deleted and each vertex has a single label. For every Hamilton cycle through $e$, the complementary edges form a perfect matching, so their assignment to faces by Lemma~\ref{lem:planar-faces} uses each label exactly once. Thus the perfect selections count all Hamilton cycles through $e$ in this case, recovering Smith's theorem for planar graphs.
	\end{remark}
	
	\subsection{Two examples}\label{subsec:planar-examples}
	
	In both examples, the vertices are denoted by $v_i$ and the root faces by $f_1,f_2$. We write $e_{ij}=v_iv_j$ for an edge. At a vertex of degree three, denote its unique label by $\lambda_i$. At a vertex with more than one marked corner, write $\lambda_{i,A}$ for the label initially assigned to its corner in face $A$, and similarly for other face names.
	
	\subsubsection{The choice of copied labels}
	
\begin{figure}[htbp]
		\centering
		\includegraphics[width=.98\linewidth]{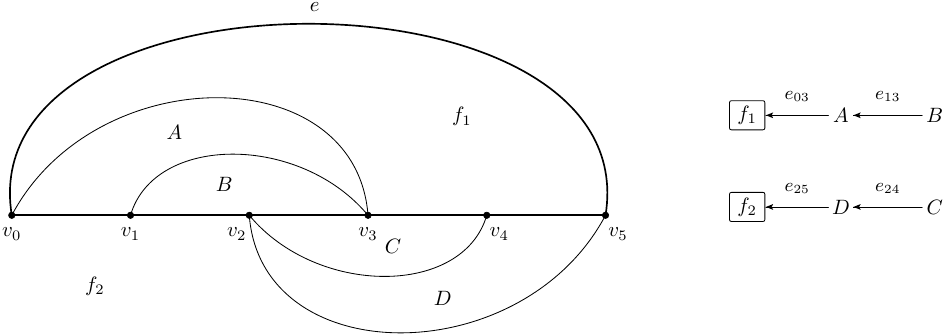}
		\caption{The first example, with $H$ in bold, and its two face trees rooted at $f_1$ and $f_2$. Tree edges are labeled by the corresponding reference edges.}
		\label{fig:planar-labels}
	\end{figure}

	Consider the graph in Figure~\ref{fig:planar-labels}, with $H=v_0v_1v_2v_3v_4v_5v_0$ and $e=e_{50}$. Its chords on one side of $H$ are $e_{03},e_{13}$, and those on the other side are $e_{24},e_{25}$. Each chord has an end-vertex of degree three.
	
	The two trees in the proof of Lemma~\ref{lem:planar-faces} are the paths $f_1AB$ and $f_2DC$, rooted at $f_1$ and $f_2$, respectively. Thus, in the order $A,B,C,D$, the reference edges are $e_{03},e_{13},e_{24},e_{25}$.
	
	Orient $H$ from $v_0$ to $v_1$ and onwards. At $v_2$, the outgoing edge $e_{23}$ is incident with $B$ and $C$. Only $(v_2,C)$ is marked, so its label $\lambda_{2,C}$ is copied to $(v_2,B)$. At $v_3$, the outgoing edge $e_{34}$ is incident with $C$ and the root face $f_1$. Neither provides a marked corner at $v_3$, so either $\lambda_{3,A}$ or $\lambda_{3,B}$ can be copied to $(v_3,C)$. Choosing $\lambda_{3,A}$ gives the cycles of labels $Q_A=(\lambda_0,\lambda_1,\lambda_{3,A})$, $Q_B=(\lambda_1,\lambda_{2,C},\lambda_{3,B})$, $Q_C=(\lambda_{2,C},\lambda_{3,A},\lambda_4)$ and $Q_D=(\lambda_{2,D},\lambda_4,\lambda_5)$, each written in boundary order.
	
	Take $\zeta=\lambda_{3,A}$ in the proof of Lemma~\ref{lem:planar-parity}. Expressing selections by their original edges in the order $A,B,C,D$, we obtain the path
	\[
	(e_{03},e_{13},e_{24},e_{25})\longrightarrow(e_{01},e_{13},e_{24},e_{25})\longrightarrow(e_{01},e_{23},e_{24},e_{25})\longrightarrow(e_{01},e_{23},e_{34},e_{25}).
	\]
	The first move retains $\lambda_0$ in $Q_A$ and introduces a second occurrence of $\lambda_1$. The next move uses its other occurrence in $Q_B$, retains $\lambda_{3,B}$ and introduces a second occurrence of $\lambda_{2,C}$. Finally, the move in $Q_C$ retains $\lambda_4$ and recovers the missing label $\lambda_{3,A}$. Deleting the edges of the last selection leaves the Hamilton cycle $v_0v_3v_1v_2v_4v_5v_0$.
	
	To see why the copying rule matters, suppose instead that $\lambda_{2,D}$ is copied to $(v_2,B)$, with all other labels unchanged. The selection $(e_{01},e_{23},e_{23},e_{45})$ then uses the label pairs
	\[
	(\lambda_0,\lambda_1),\qquad(\lambda_{2,D},\lambda_{3,B}),\qquad(\lambda_{2,C},\lambda_{3,A}),\qquad(\lambda_4,\lambda_5).
	\]
	Every label occurs once, but the original edge $e_{23}$ is chosen twice.
	
	Together with the reference selection, this accounts for all perfect selections of the altered system. Indeed, $\lambda_0$ forces $Q_A$ to choose $e_{03}$ or $e_{01}$. If it chooses $e_{03}$, then $Q_B$ must cover $\lambda_1$ and $\lambda_{3,B}$, forcing $e_{13}$, while $Q_C$ must avoid $\lambda_{3,A}$, forcing $e_{24}$; the remaining choice is $e_{25}$ in $Q_D$. If $Q_A$ chooses $e_{01}$, then $Q_B$ must cover $\lambda_{3,B}$ without using $\lambda_1$, forcing $e_{23}$. This uses $\lambda_{2,D}$, so $Q_D$ must choose $e_{45}$, leaving $e_{23}$ for $Q_C$.
	
	\subsubsection{The preliminary deletion of chords}
	
\begin{figure}[htbp]
		\centering
		\includegraphics[width=.55\linewidth]{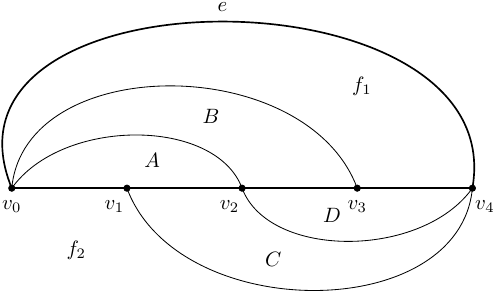}
		\caption{The second example before pruning. Both end-vertices of $e_{02}$ have degree four.}
		\label{fig:planar-pruning}
	\end{figure}

	The next example shows why we prune the chords before applying the labeling rule. Consider the graph in Figure~\ref{fig:planar-pruning}, with $H=v_0v_1v_2v_3v_4v_0$ and $e=e_{40}$. Its chords are $e_{02},e_{03},e_{14},e_{24}$, which are the reference edges of $A,B,C,D$, respectively.
	
	Suppose that all four chords are retained and that $H$ is oriented from $v_0$ to $v_1$ and onwards. The outgoing edge $e_{23}$ at $v_2$ is incident with $B$ and $D$. Since $(v_2,D)$ is marked and $(v_2,B)$ is unmarked, the rule copies $\lambda_{2,D}$ to $(v_2,B)$. The only label at $v_3$ is $\lambda_3$.
	
	The selection $(e_{02},e_{02},e_{14},e_{34})$ in the order $A,B,C,D$ uses the pairs
	\[
	(\lambda_{0,A},\lambda_{2,A}),\qquad(\lambda_{0,B},\lambda_{2,D}),\qquad(\lambda_1,\lambda_{4,C}),\qquad(\lambda_3,\lambda_{4,D}).
	\]
	All eight labels occur exactly once, but $e_{02}$ is chosen twice. Thus the labeling rule alone does not guarantee Claim~\ref{cl:planar-agreement}.
	
	\Needspace{6\baselineskip}
	If we first delete $e_{02}$, the faces $A$ and $B$ merge into a face $A'$ bounded by $v_0v_1v_2v_3v_0$. Each remaining chord now has an end-vertex of degree three. Labeling the pruned graph afresh, the reference selection in the order $A',C,D$ is $(e_{03},e_{14},e_{24})$. The selection $(e_{01},e_{24},e_{34})$ uses the pairs $(\lambda_0,\lambda_1)$, $(\lambda_2,\lambda_{4,C})$ and $(\lambda_3,\lambda_{4,D})$. It is therefore perfect and gives the second Hamilton cycle $v_0v_3v_2v_1v_4v_0$.
	
	\section*{Use of artificial intelligence}
	
OpenAI's ChatGPT and Codex generated the main proof ideas for this project. Through repeated discussions with these tools, I obtained simplified versions of the proofs, which I then revised and simplified further based on my own understanding. AI also assisted in writing and revising the manuscript. I have independently checked all the proofs and take full responsibility for the content of this paper.
	
	\bibliographystyle{abbrv}
	\bibliography{paper}
\end{document}